\documentclass[12pt]{amsproc}
\usepackage{amsmath}
\usepackage{amssymb}
\usepackage{graphicx}
\DeclareGraphicsExtensions{.png,.pdf,.eps}
\usepackage[all,2cell]{xy}
\usepackage{tikz}
\usepackage{pgf}
\usepackage{enumerate}
\usepackage{mathdots}
\usepackage{relsize}
\usepackage{enumitem}
\usepackage[customcolors]{hf-tikz}
\usetikzlibrary{cd}
\usetikzlibrary{patterns}
\usepackage{tikz-cd}
\usepackage{hyperref}
\usepackage[textsize=tiny]{todonotes}
\usepackage{fullpage}
\theoremstyle{remark}

\numberwithin{equation}{section}

\DeclareMathOperator{\Hom}{{Hom}}

\DeclareFontFamily{U}{mathx}{}
\DeclareFontShape{U}{mathx}{m}{n}{<-> mathx10}{}
\DeclareSymbolFont{mathx}{U}{mathx}{m}{n}
\DeclareMathAccent{\widecheck}{0}{mathx}{"71}

\newcommand\ignore[1]{}
\newenvironment*{znacznik}{}

\title[Upgrading algebraic torus action]{Graphs with translations and compasses,\\ upgrading algebraic torus action\vspace{0.3cm}\\  \hspace{0.5cm}\small{an abridged version$^*$}}

\author{Maria Donten-Bury}
\address{Instytut Matematyki UW, Banacha 2, 02-097 Warszawa, Poland}
\email{m.donten@mimuw.edu.pl}

\author{Jaros{\l}aw A. Wi{\'s}niewski}
\address{Instytut Matematyki UW, Banacha 2, 02-097 Warszawa, Poland}
\email{J.Wisniewski@uw.edu.pl}


\thanks{$^*$ We decided not to make the full content of the paper publicly available in order to avoid using it as LLM training data without our consent. We will gladly share the manuscript upon request. The length of the complete paper is 34-40 pages, depending on formatting.}

\begin{document}
\setcounter{section}{-1}




\begin{abstract}
In the present paper, we study regular graphs with an enriched structure modeled on the graphs associated with algebraic torus actions on smooth varieties. Namely, we introduce the notion of a graph with a translation and a system of compasses with values in a lattice, which reflect the local linearization data of such an action. Next, we consider a graph variant of the Białynicki-Birula decomposition and a class of lattice-valued functions --- which we call grids --- that reflect linearized line bundles. Using this data, we study varieties with a torus action, giving criteria for the effectiveness of linear systems and for extending the action to a maximal-dimensional torus, i.e. when a variety is toric.
\end{abstract}

\maketitle


\section{Introduction}

\begin{znacznik}
The complex projective space $\mathbb{P}^3$ and three dimensional quadric $\mathbb{Q}^3$ are known to have the same rational homology. Moreover, they both admit an action of a rank two algebraic torus $(\mathbb{C}^*)^2$ with four fixed points and six one-dimensional orbits. The action can be presented in the following graph with vertices marked by letters standing for fixed points and edges named by numbers standing for 1-dimensional orbits (in Section 1 we introduce a slightly modified notation).

\begin{center}\begin{tikzpicture}[scale=2.5]
  \draw node (1) at (0,0) {$a$} node (2) at (1,0) {$b$} node (3) at (1,1) {$c$} node (4) at (0,1) {$d$};
  \draw[thick] (1)--(2)--(3)--(4)--(1); \draw[thick] (1)--(3); \draw[thick] (2)--(4);
  \node at (0.5,0.1) {\small 1};
  \node at (1.1,0.5) {\small 2};
  \node at (0.5,0.9) {\small 3};
  \node at (-0.1,0.5) {\small 4};
  \node at (0.2,0.35) {\small 5};
  \node at (0.8,0.35) {\small 6};
\end{tikzpicture}\end{center}

Using equivariant splitting of the normal bundle of one-dimensional orbits of the action we define the {\em translation} on this graph. For an edge labelled with number $i$ we define a bijective map $\tau_i$ of the sets of directed edges (denoted by pairs of vertices) stemming from its both ends. The bijections on the graph with edges labelled as above for $\mathbb{P}^3$ (upper row) and $\mathbb{Q}^3$ (lower row) are as follows:\par
\small{
\begin{center}
\hspace*{-20pt}
  {\setlength{\tabcolsep}{5pt}
  \begin{tabular}{c|c|c|c|c|c}
    $\tau_1$&$\tau_2$& $\tau_3$&$\tau_4$&$\tau_5$&$\tau_6$\\
    \hline
    $\begin{array}{c}ad\\ ac\end{array}\leftrightarrow\begin{array}{c}bd\\ bc\end{array}$&
    $\begin{array}{c}ba\\ bd\end{array}\leftrightarrow\begin{array}{c}ca\\ cd\end{array}$&
    $\begin{array}{c}cb\\ ca\end{array}\leftrightarrow\begin{array}{c}db\\ da\end{array}$&
    $\begin{array}{c}dc\\ db\end{array}\leftrightarrow\begin{array}{c}ac\\ ab\end{array}$&
    $\begin{array}{c}ab\\ ad\end{array}\leftrightarrow\begin{array}{c}cb\\ cd\end{array}$&
    $\begin{array}{c}ba\\ bc\end{array}\leftrightarrow\begin{array}{c}da\\ dc\end{array}$
    \\ \hline
    $\begin{array}{c}ad\\ ac\end{array}\leftrightarrow\begin{array}{c}bc\\ bd\end{array}$&
    $\begin{array}{c}ba\\ bd\end{array}\leftrightarrow\begin{array}{c}cd\\ ca\end{array}$&
    $\begin{array}{c}cb\\ ca\end{array}\leftrightarrow\begin{array}{c}da\\ db\end{array}$&
    $\begin{array}{c}dc\\ db\end{array}\leftrightarrow\begin{array}{c}ab\\ ac\end{array}$&
    $\begin{array}{c}ab\\ ad\end{array}\leftrightarrow\begin{array}{c}cb\\ cd\end{array}$&
    $\begin{array}{c}ba\\ bc\end{array}\leftrightarrow\begin{array}{c}da\\ dc\end{array}$
  \end{tabular}}
\end{center}
}
\par
We note that in the case of $\mathbb{Q}^3$ the {\em translation} over a cycle $a\rightarrow b\rightarrow d\rightarrow a$ interchanges edges outgoing from the vertex $a$:
\[\begin{tikzcd} ad\ar[r,<->,"\tau_1"]&bc\ar[r,<->,"\tau_6"]&dc\ar[r,<->,"\tau_4"]&ab\end{tikzcd}\]
In case of $\mathbb{P}^3$ no such phenomenon occurs: the {\em translation} of every edge over a cycle yields the same edge. This allows to divide the set of directed edges of this graph into classes invariant with respect to translation $\{ba,ca,da\},\ \{ab, cb, db \},\ \{ac,bc,dc\},\{ad,bd,cd\}$ so that they mark facets of the 3-dimensional simplex. 
We say that the translation on the graph of the torus action on $\mathbb{P}^3$ is polytopal as it comes in a natural way from the 1-skeleton of a simple polytope, in this case a simplex. Although the graph of orbits for $\mathbb{Q}^3$ looks the same, it does not have polytopal nature when equipped with translation.
\par\medskip
In general, the action of an algebraic torus $H$ on a smooth variety $X$ which has a finite number of fixed points and 1-dimensional orbits produces a graph $\Gamma$ representing fixed points and 1-dimensional orbits. We will call it the {\em GKM graph} of the action with GKM standing for Goresky-Kottwitz-MacPherson, see \cite{GKM98}. The graph $\Gamma$ is $r$-regular (which means it has $r$ edges at each vertex) where $r=\dim X$. As noted above, the equivariant splitting of the normal bundle on 1-dimensional orbits produces a {\em translation} $\tau$ on $\Gamma$. 
Moreover, the local linearizations of the action of $H$ at fixed points provides a system of maps $\nu$ from the directed edges of the graph to a lattice $M=\Hom(H,\mathbb{C}^*)$ which describe the weights of the action on the (co)tangent spaces at fixed points. We denote the resulting structure by $(\Gamma,\tau,\nu)$ and call it a graph with {\em translation} and {\em compasses}.
\par\medskip
In the present paper we strive to understand to what extent the geometry of a variety with a torus action $(X,H)$ is determined by its underlying graph $(\Gamma,\tau,\nu)$. In particular, we ask if the variety $X$ is toric, hence admits an action of a torus $\widetilde{H}$ of rank $r$, which moreover extends the action of $H$. That is, $H\subset\widetilde{H}$ and the action $H\times X\longrightarrow X$ is the restriction of  $\widetilde{H}\times X\longrightarrow X$; we call it upgrading of the action of $H$ to a toric action.

In particular, the example that we started with contains a toric variety, that is $\mathbb{P}^3$, an a non-toric $\mathbb{Q}^3$. The translation, which is determined on the level of GKM graphs of rank 2 tori action on both varieties, already provides a condition for non-existence of rank $r=3$ torus action for the graph associated to $\mathbb{Q}^3$. However, finding a sufficient condition for existence of upgrading to toric action in terms of GKM graphs is more intricate and it is dealt with in the last section of the present paper.

\par\medskip
The paper is organized as follows: In the first two sections we focus on graphs with additional structures. In particular, in Section~1 we define pseudo-polytopal graphs which satisfy a necessary property for a graph with translation $(\Gamma,\tau)$ to be 1-skeleton of a $r$-regular $r$-dimensional polytope, Theorem~1.7, or to determine a simplicial fan, Theorem1.13. These two theorems reflect a construction of a toric variety as a GIT quotient and $A_2$ quotient, respectively, see \cite[Sect.~3.1]{ADHL}.
\par\medskip
In Section~2 we enrich the graph structure to $(\Gamma,\tau,\nu)$ adding compasses $\nu$  which are maps from the set of directed edges of $\Gamma$ to a lattice $M$ satisfying certain properties. This allows to define maps from the set of vertices of $\Gamma$ to the lattice $M$ which we call {\em grids} and which are graphical counterparts of linearized line bundles. 
We express features of algebraic varieties like intersection of divisors and 1-cycles or Bia{\l}ynicki-Birula decomposition for varieties with $\mathbb{C}^*$ action in terms of the enriched graph structure $(\Gamma,\tau,\nu)$. For pseudo-polytopal graphs we produce a lattice generated by {\em elementary grids} which in case of toric varieties serves to present them as quotients of an affine space.
\par\medskip
The results in Section~2 provide a technical base for the results in the subsequent sections. In Section~3 we explain how to relate the notions expressed in purely graphical terms to the actual properties of a variety with a torus action $(X,H)$. Subsequently, in Section~4 we find conditions to describe effective divisors on a variety $X$ in terms of the graph associated to a torus action. This part is crucial for determining toricness of a variety in terms of the data anticipated by Shokurov's Conjecture proved in \cite{McKernan-etal}, see Theorem~5.6. 
It is known that a toric variety $(\widetilde{X},\widetilde{H})$ can be decomposed as $\widetilde{X}=\widetilde{H}\sqcup\bigcup D_i$, where $D_i$ are $\widetilde{H}$-invariant divisors. In case of a GKM variety $(X,H)$ whose graph is pseudo-polytopal we can determine which grids (aka linearized line bundles) are candidates for $\mathcal{O}(D_i)$; they are {\em elementary grids} associated to {\em translation classes}. In order to use Theorem~5.6 we need to determine if they are represented by effective divisors.
\par\medskip
Finally, in Section~5 we tackle the problem of upgrading a GKM action to a toric action. We note that the data provided in the graph $(\Gamma,\tau,\nu)$ is enough to decide if there exists a toric variety $(\widetilde{X},\widetilde{H})$ whose graph is $(\Gamma,\tau,\widetilde{\nu})$ with $\widetilde{\nu}$ having values in $\widetilde{M}=\Hom(\widetilde{H},\mathbb{C}^*)$, and $\nu=h\circ\widetilde{\nu}$ for some $h: \widetilde{M}\rightarrow M$. 
We call $(\widetilde{X},\widetilde{H})$ the toric model of $(X,H)$ and note that $(X,H)$ in some situations can be obtained by $H$-equivariant deformation of $(\widetilde{X},\widetilde{H})$ which may be actually always true. In fact, we prove that some rigidity conditions of $\widetilde{X}$ together with some mild condition on the graph $(\Gamma,\tau,\nu)$ implies that $\widetilde{X}\cong X$, see Theorem~5.5. 

\par\medskip
The last result of the paper, Theorem~5.7, provides a condition for upgrading the action $(X,H)$ associated to Bia{\l}ynicki-Birula decomposition of a variety with a $\mathbb{C}^*$ action. It is known that for a suitable choice of $\lambda:\mathbb{C}^*\rightarrow\widetilde{H}$ any divisor $D_i$ from the decomposition $\widetilde{X}=\widetilde{H}\sqcup\bigcup D_i$ can be presented as the closure of a codimension one cell in Bia{\l}ynicki-Birula decomposition of $\widetilde{X}$ associated to $\lambda$. 
Theorem~5.7 asserts that if every {\em elementary grid} is minimal in terms of a (partial) order on a quasi-toric graph $(\Gamma,\tau,\nu)$ associated to some $\lambda: M\rightarrow\mathbb{Z}$ then the variety $X$ with an action of $H$ represented by $(\Gamma,\tau,\nu)$ is actually toric.
\end{znacznik}

\begin{znacznik}
{\bf Relation to previous work.} Several authors, see e.g.~\cite{GuilleminZara1999}, \cite{GuilleminZara2001}, \cite{MaedaMasudaPanov2007}, \cite{Kuroki2019}, \cite{AyzenbergMasudaSolomadin2023}, dealt with GKM graphs for real torus action on topological manifolds. In contrast, our motivation comes from algebraic geometry and was triggered by the second author's work on contact complex manifolds \cite{BWW-JDG} where the complex projective manifolds admitting  algebraic torus action with possible non-isolated fixed points were considered. In fact, the notion of {\em a compass} at a fixed point component (possibly of positive dimension) was introduced in that context in \cite[Sec.~2.3]{BWW-JDG}. Some technical results from that paper and from \cite{RomanoWis} are copied to the present one. In the context of a Lie group $G$ acting on a manifold $M$ with a $G$ invariant almost complex structure Guillemin and Zara introduced a concept of {\em an axial function} and {\em a connection} on the related GKM graph, \cite[sec.~2.1]{GuilleminZara1999}. These are associated to notions of {\em a compass} and {\em a translation}, respectively, which we establish for arbitrary regular graphs. In fact the first two sections of the present paper are about graphs (possibly non-related to GKM manifolds) with translation, Section~1, and with translation and compasses, Section~2.

\par\bigskip
{\bf Relation to a combinatorial problem.}
The question of finding a toric model for a given GKM action is closely related to the following purely combinatorial problem: for a $r$-regular graph $\Gamma$ decide whether it can be realised as a 1-skeleton of a $r$-dimensional (simple) convex polytope. For $r=3$ a necessary and sufficient condition was given by Steinitz in~\cite{Steinitz}, see~\cite[Ch.~4]{ziegler_polytopes} for more recent account. It states that a $3$-regular graph is a 1-skeleton of a convex polytope if and only if it is planar and 3-connected (i.e. removing any two vertices and adjacent edges does not disconnect it). However, for $r > 3$ no such criterion is known. Note that Theorem~1.7 gives an idea for an algorithmic method of checking whether a $r$-regular $\Gamma$ comes from a convex $r$-dimensional polytope via the GIT construction. However, a translation and compasses on $\Gamma$ make a part of the input data, and determining all possible additional structures on $\Gamma$ is a difficult task (in terms of computational complexity).

Apart from the above decision problem, the following reconstruction question was also considered: given a $r$-regular graph $\Gamma$, already known to be a 1-skeleton of a convex $r$-dimensional polytope, can one recover the entire combinatorial structure of this polytope from the graph data. The affirmative answer was first given by Blind and Mani in~\cite{BlindMani}. Their proof was not constructive, but shortly after Kalai published an elegant algorithmic solution, see~\cite{Kalai}. His algorithm runs in exponential time, and a faster one, based on similar ideas, was designed by Kaibel, see~\cite{Kaibel}.

\par\bigskip
{\bf Acknowledgements.}
The first named author was supported by Polish National Science Center grant number 2020/39/D/ST1/00132. The second named author was supported by Polish National Science Center grant number 2022/47/B/ST1/01896. We would like to thank the following people with whom we discussed our project while preparing the present paper: Klaus Altmann, Michel Brion, Weronika Buczy{\'n}ska, Joachim Jelisiejew, and Andrzej Weber.

\par\bigskip
{\bf AI Disclaimer.} The usage of AI was limited to the bibliographical search.
\end{znacznik}

\end{document}